\documentclass[12pt,a4paper,reqno]{amsart}
\usepackage{amsmath}
\usepackage{amsfonts}
\usepackage{amssymb}
\usepackage{amsthm}
\usepackage{enumerate}
\usepackage{centernot}
\usepackage{fullpage}
\usepackage{mathrsfs}
\usepackage{graphicx}
\usepackage[colorlinks,
linkcolor=blue,
anchorcolor=green,
citecolor=blue
]{hyperref}
\usepackage{color}

\theoremstyle{plain}
\newtheorem{fact}[]{Fact}

\newtheorem{proposition}[]{Proposition}
\newtheorem{lemma}[]{Lemma}
\newtheorem{theorem}[]{Theorem}
\newtheorem{corollary}[]{Corollary}

\newtheorem{remark}[]{Remark}

\newcommand{\E}{\mathbb{E}}

\newcommand{\R}{\mathbb{R}}
\newcommand{\C}{\mathbb{C}}
\newcommand{\D}{\mathcal{D}}
\newcommand{\RR}{\mathcal{R}}
\newcommand{\1}{\mathbf{1}}
\newcommand{\im}{\operatorname{Im}}
\newcommand{\re}{\operatorname{Re}}
\newcommand{\LY}{\mathrm{LY}}
\newcommand{\ii}{\mathrm{i}}
\newcommand{\op}{\mathrm{op}}

\title[A multicomponent Lee--Yang theorem]{A Multicomponent Lee--Yang Theorem }

\author{Yuxuan Sun}
\address{Qiuzhen College, Tsinghua University, Beijing 100084, China.}
\email{yx-sun23@mails.tsinghua.edu.cn}

\begin{document}
\begin{abstract}
We prove a multicomponent Lee--Yang theorem for radial single-spin measures under the maximum coupling condition
$J_{ij}^{(1)}\geq\max_{2\leq\alpha\leq N}|J_{ij}^{(\alpha)}|$.
The single-spin Lee--Yang condition is imposed after multiplication by a Gaussian weight determined by the couplings.
In particular, we obtain the Lee--Yang theorem for the classical $O(N)$ model on arbitrary finite graphs for every $N\geq 2$.
\end{abstract}
\maketitle

\section{Introduction}\label{sec:intro}
Yang and Lee~\cite{YL52} related the occurrence of phase transitions to the accumulation of zeros of the partition function in the thermodynamic limit.
In their second paper, Lee and Yang~\cite{LY52} proved that, for a finite ferromagnetic Ising model, all zeros lie on the unit circle in the fugacity plane.
Equivalently, all zeros in the uniform magnetic field are purely imaginary.
For a review of Lee--Yang zeros and their applications to equilibrium and nonequilibrium phase transitions, see Bena, Droz and Lipowski~\cite{BDL05}.

%How do the zeros move as the couplings or the volume increase?
%Hou, Jiang and Newman~\cite{HJN23} studied the motion of the Lee--Yang zeros when a single Ising coupling varies.
%Of particular interest is the first zero, i.e., the one closest to the origin in the upper half-plane.
%Camia, Jiang and Newman~\cite{CJN23,CJN26} used the monotonicity of Ursell functions to show that its modulus is nonincreasing in each ferromagnetic coupling.
%For the nearest-neighbor Ising model on $\Z^d$, Jiang and Newman~\cite{JN24} proved that this modulus decreases to the radius of analyticity of the infinite-volume free energy at zero field as the volume increases to $\Z^d$.

The circle theorem has also been extended to more general spin systems.
Ruelle~\cite{R71} obtained bounds on the location of zeros for classical spin systems.
Simon and Griffiths~\cite{SG73} used an approximation by Ising ferromagnets to prove a Lee--Yang theorem for the $(\varphi^4)_2$ field theory.
Newman~\cite{N74} extended the theorem to generalized Ising systems with a broad class of single-spin measures. See~\cite{HJN23,CJN23,CJN26,JN24} for recent developments on motion of Lee--Yang zeros.

In this paper we consider $N$-component spins, $N\geq 2$.
Let $V$ be a finite nonempty set. For each $1\leq \alpha\leq N$, let $J^{(\alpha)}=(J_{ij}^{(\alpha)})_{i,j\in V}$ be a real symmetric matrix. Set
\[
 A:=J^{(1)},\qquad
 J_{ij}:=\operatorname{diag}\bigl(J_{ij}^{(1)},\ldots,J_{ij}^{(N)}\bigr),\qquad
 U_J(x):=\frac12\sum_{i,j\in V} x_i\cdot J_{ij}x_j.
\]
For single-spin measures $\nu_i$ on $\R^N$, the partition function is
\[
 Z_{\nu,J}(h):=\int_{(\R^N)^V} e^{U_J(x)+h\cdot x}\prod_{i\in V}\nu_i(dx_i),\qquad
 h\cdot x:=\sum_{i\in V} h_i\cdot x_i.
\]
We often omit $J$ when the interaction is clear. We use the bilinear dot product $u\cdot v:=\sum_{\alpha=1}^N u_\alpha v_\alpha$ for $u,v\in\C^N$. Define
\[
 q(u):=u\cdot u,\qquad |u|^2:=u\cdot\bar u,\qquad u=(u_1,u_\perp),
\]
where $u_\perp:=(u_2,\ldots,u_N)$, and
\[
 \D:=\{u\in\C^N:\re u_1>|\im u_\perp|\}.
\]
We write $x_i^{(\alpha)}$ for coordinate $\alpha$ of the spin at site $i$, and $x_\alpha$ for coordinate $\alpha$ of a single vector $x\in\C^N$.

For vector spins, Lieb and Sokal~\cite{LS81} proved a Lee--Yang theorem under the coupling condition
\[
 J_{ij}^{(1)}\geq\sum_{\alpha=2}^N |J_{ij}^{(\alpha)}|.
\]
This excludes positive isotropic couplings when $N\geq 3$.
We show that the sum can be replaced by the maximum, as proposed by Lieb and Sokal, under suitable assumptions on the single-spin measures.

A measure $\mu$ on $\R^N$ is \textbf{radial} if it is invariant under all orthogonal transformations of $\R^N$. For a nonzero finite positive radial measure $\mu$ on $\R^N$ and $c\geq 0$, write
\begin{equation}\label{eq:single}
 \LY_\mu(c):\qquad
 \int_{\R^N} e^{t x_1-c|x|^2}\,\mu(dx)\neq 0
 \qquad(\re t\neq 0),
\end{equation}
whenever the integral converges absolutely for every $t\in\C$. Our main result is the following multicomponent Lee--Yang theorem.

\begin{theorem}\label{thm:main}
Assume the \textbf{maximum coupling condition}
\begin{equation}\label{eq:max}
 A_{ij}\geq \max_{2\leq \alpha\leq N}|J_{ij}^{(\alpha)}|,\qquad i,j\in V,
\end{equation}
and put
\[
 c_i:=\frac12\sum_{j\in V} A_{ij},\qquad i\in V.
\]
Let $\nu_i$ ($i\in V$) be nonzero finite positive radial measures on $\R^N$ satisfying:
\begin{enumerate}[{\rm (i)}]
 \item $\int_{\R^N} e^{\delta|x|^2}\,\nu_i(dx)<\infty$ for some $\delta>0$ and all $i\in V$;
 \item $Z_{\nu,J}(h)<\infty$ for every $h\in(\R^N)^V$;
 \item $\LY_{\nu_i}(c_i)$ holds for every $i\in V$.
\end{enumerate}
Then $Z_{\nu,J}$ is entire on $(\C^N)^V$ and
\[
 Z_{\nu,J}(h)\neq 0,\qquad \forall\, h\in\D^V.
\]
Moreover, {\rm (i)} and {\rm (ii)} hold whenever there exists $\beta>\frac12\|A\|_{\op}$ such that
\begin{equation}\label{eq:mom}
 \int_{\R^N} e^{\beta|x|^2}\,\nu_i(dx)<\infty,\qquad i\in V.
\end{equation}
\end{theorem}

\begin{remark}
The constants in~\eqref{eq:max} and in the definition of $\D$ are sharp even for spins on the unit sphere. See Proposition~\ref{prop:sharp} in Appendix~\ref{sec:sharp}.
\end{remark}

For spins on a sphere, the Gaussian weight in~\eqref{eq:single} is constant. The product formula for Bessel functions then gives the single-spin Lee--Yang property.

\begin{corollary}\label{cor:sphere}
Assume~\eqref{eq:max}, and let $\omega_i$ be the uniform probability measure on $R_i\mathbb S^{N-1}$ with $R_i>0$ ($i\in V$). Then $Z_{\omega,J}(h)\neq 0$ for every $h\in\D^V$.
\end{corollary}

For $R_i=1$ and $J_{ij}=A_{ij}I$, Corollary~\ref{cor:sphere} gives the Lee--Yang theorem for the classical $O(N)$ model on finite graphs.
In particular, for $h_i=te_1$ at every site, the corollary and spin-flip symmetry imply that all zeros in $t$ are purely imaginary.
The isotropic case of Corollary~\ref{cor:sphere} was proved in~\cite[\href{https://arxiv.org/pdf/2612.44175}{Theorem~1.1}]{Liu26}.
Both proofs use a Gaussian representation but differ in the stability argument.
Liu's work~\cite{Liu26} uses a quadratic criterion for conic stability, while we prove preservation of real-rootedness by induction on the degree (Lemma~\ref{lem:heat}).

Our second corollary concerns finite convolutions of radial measures.

\begin{corollary}\label{cor:radial}
Assume~\eqref{eq:max}. Let $\nu_i=\mu_{i1}*\cdots*\mu_{im_i}$ ($m_i\geq 1$, $i\in V$), where each $\mu_{ik}$ is a nonzero finite positive radial measure on $\R^N$. Suppose~\eqref{eq:mom} holds for some $\beta>\frac12\|A\|_{\op}$ and
\begin{equation}\label{eq:testweight}
 \LY_{\mu_{ik}}(C_i)\ \text{holds for all }i\in V,\ 1\leq k\leq m_i,\qquad
 C_i:=\frac12\sum_{j\in V} m_j A_{ij}.
\end{equation}
Then $Z_{\nu,J}$ is entire on $(\C^N)^V$ and $Z_{\nu,J}(h)\neq 0$ for every $h\in\D^V$. In particular, it suffices to test all factors at $\max_{i\in V} C_i$, or to assume $\LY_{\mu_{ik}}(c)$ for every $c\geq 0$.
\end{corollary}

To see how the maximum in~\eqref{eq:max} enters the proof, fix a pair $(i,j)$ with $A_{ij}>0$.
Then $C:=J_{ij}/A_{ij}$ is a diagonal contraction with $C_{11}=1$.
For independent standard Gaussian vectors $\xi,\xi'$ in $\R^N$, set
\[
 Y:=\xi,\qquad Y':=C\xi+\sqrt{I-C^2}\,\xi'.
\]
Both $Y$ and $Y'$ are standard Gaussian vectors with $Y_1=Y'_1$ and $\E[Y(Y')^{\mathsf T}]=C$. Hence
\[
 \E\!\left[e^{\sqrt{A_{ij}}(Y\cdot x_i+Y'\cdot x_j)}\right]
 =e^{x_i\cdot J_{ij}x_j}\,e^{A_{ij}(|x_i|^2+|x_j|^2)/2}.
\]
The last factor accounts for the Gaussian weights $e^{-c_i|x_i|^2}$ in~\eqref{eq:single}.

In Section~\ref{sec:proof} we use this representation and the single-spin factorization in Lemma~\ref{lem:weights} to reduce Theorem~\ref{thm:main} to a Gaussian averaging lemma (Lemma~\ref{lem:avg}).
We prove the lemma in Section~\ref{sec:avg} and the two corollaries in Section~\ref{sec:cor}.

\section{Proof of Theorem~\ref{thm:main}}\label{sec:proof}
\subsection{The Gaussian field}\label{subsec:gauss}
For each ordered pair $e=(i,j)\in V\times V$ with $A_{ij}>0$, define
\[
 C_e:=J_{ij}/A_{ij},\qquad
 P:=(I,0),\qquad
 Q_e:=\bigl(C_e,\sqrt{I-C_e^2}\bigr).
\]
By~\eqref{eq:max}, $C_e^{(1)}=1$ and $|C_e^{(\alpha)}|\leq 1$ ($2\leq\alpha\leq N$), so $I-C_e^2\geq 0$ is diagonal with $(I-C_e^2)_{11}=0$, and
\[
 PP^{\mathsf T}=Q_eQ_e^{\mathsf T}=I,\qquad
 PQ_e^{\mathsf T}=C_e,\qquad
 (Pu)_1=(Q_eu)_1=u_1\quad(u\in\R^{2N}).
\]
Take independent $\xi_e\sim\mathcal N(0,I_{2N})$ and define
\[
 (B_eu)_k:=\1_{\{k=i\}}Pu+\1_{\{k=j\}}Q_eu,\qquad
 X:=\sum_{e=(i,j):\,A_{ij}>0}\sqrt{A_{ij}/2}\,B_e\xi_e.
\]
Since $B_e\xi_e\cdot x=\xi_e\cdot(P^{\mathsf T}x_i+Q_e^{\mathsf T}x_j)$, $A_{ij}=A_{ji}$, and $A_{ij}=0\Rightarrow J_{ij}=0$ by~\eqref{eq:max},
\begin{align}
 \log\E\!\left[e^{X\cdot x}\right]
 &=\frac14\sum_{e=(i,j):\,A_{ij}>0}A_{ij}\bigl|P^{\mathsf T}x_i+Q_e^{\mathsf T}x_j\bigr|^2\notag\\
 &=\frac14\sum_{e=(i,j):\,A_{ij}>0}A_{ij}\bigl(x_i\cdot PP^{\mathsf T}x_i+x_j\cdot Q_eQ_e^{\mathsf T}x_j+2x_i\cdot PQ_e^{\mathsf T}x_j\bigr)\notag\\
 &=\frac14\sum_{i,j\in V}A_{ij}(|x_i|^2+|x_j|^2)+\frac12\sum_{i,j\in V}x_i\cdot J_{ij}x_j
 =\sum_{i\in V}c_i|x_i|^2+U_J(x).\label{eq:gauss}
\end{align}

Under hypotheses (i) and (ii) of Theorem~\ref{thm:main}, define
\[
 \Phi_i(w):=\int_{\R^N} e^{w\cdot x-c_i|x|^2}\,\nu_i(dx),\qquad w\in\C^N.
\]
For every $h\in(\C^N)^V$, Tonelli's theorem and~\eqref{eq:gauss} give
\[
 \E\!\int_{(\R^N)^V}\left|e^{\sum_i((h_i+X_i)\cdot x_i-c_i|x_i|^2)}\right|\prod_{i\in V}\nu_i(dx_i)
 =Z_{\nu,J}(\re h)<\infty,
\]
so Fubini's theorem yields
\begin{equation}\label{eq:bridge}
 Z_{\nu,J}(h)=\E\!\left[\prod_{i\in V}\Phi_i(h_i+X_i)\right],\qquad h\in(\C^N)^V.
\end{equation}

\subsection{Gaussian averaging and single-spin transforms}
Let $\mathcal L$ consist of all entire functions of the form
\[
 F(u)=Ce^{\alpha u}\prod_j(1+b_ju),\qquad
 C>0,\quad \alpha\geq 0,\quad b_j>0,\quad \sum_j b_j<\infty,
\]
where the product may be empty, finite, or countably infinite. We first state the Gaussian averaging lemma as a black box; its proof is given in Section~\ref{sec:avg}.

\begin{lemma}\label{lem:avg}
Let $F_i\in\mathcal L$ ($i\in V$) and set $f(h):=\prod_{i\in V}F_i(q(h_i))$. If $\E[f(h+X)]<\infty$ for every $h\in(\R^N)^V$, then $h\mapsto\E[f(h+X)]$ is entire on $(\C^N)^V$ and has no zeros in $\D^V$.
\end{lemma}

We next connect the single-site condition~\eqref{eq:single} to the class $\mathcal L$ and show that the admissible weights form an initial interval.

\begin{lemma}\label{lem:weights}
Let $\mu$ be a nonzero finite positive radial measure on $\R^N$ with $\int e^{\delta|x|^2}\,\mu(dx)<\infty$ for some $\delta>0$. If $\LY_\mu(c)$ holds for some $c\geq 0$, then
\[
 \int_{\R^N} e^{w\cdot x-c|x|^2}\,\mu(dx)=F(q(w))\quad\text{with }F\in\mathcal L,
\]
and $\LY_\mu(b)$ holds for every $0\leq b\leq c$.
\end{lemma}

\begin{proof}
Since $|w\cdot y|\leq |w|\,|y|\leq\delta|y|^2+|w|^2/(4\delta)$, $\Phi(w):=\int e^{w\cdot y-c|y|^2}\,\mu(dy)$ is entire on $\C^N$. For $w\in\R^N$, radial invariance (rotating $w$ to $|w|e_1$) and reflection $y_1\mapsto -y_1$ give
\[
 \Phi(w)=\int_{\R^N} e^{|w|y_1-c|y|^2}\,\mu(dy)=F(q(w)),\qquad
 F(u):=\sum_{k=0}^\infty\frac{u^k}{(2k)!}\int_{\R^N} y_1^{2k}e^{-c|y|^2}\,\mu(dy).
\]
By the identity theorem, $\Phi(w)=F(q(w))$ for all $w\in\C^N$.

For $u=t^2\in\C$ (with $|t|=\sqrt{|u|}$),
\[
 |F(u)|=\left|\int_{\R^N} e^{ty_1-c|y|^2}\,\mu(dy)\right|
 \leq\int_{\R^N} e^{\sqrt{|u|}\,|y|}\,\mu(dy)
 \leq e^{|u|/(4\delta)}\int_{\R^N} e^{\delta|y|^2}\,\mu(dy),
\]
so $F$ has order at most $1$. Also $F(0)>0$, and by $\LY_\mu(c)$,
\[
 F(t^2)=0\quad\Longrightarrow\quad t\in\ii\R\setminus\{0\}\quad\Longrightarrow\quad t^2<0.
\]
Writing the zeros of $F$ as $-1/b_j$ ($b_j>0$) with multiplicities, Hadamard factorization gives
\[
 F(u)=F(0)e^{du}\prod_j\bigl[(1+b_ju)e^{-b_ju}\bigr],\qquad d:=\frac{F'(0)}{F(0)}.
\]
Because all Taylor coefficients of $F$ are nonnegative, for every $u>0$,
\[
 0\leq\frac{F'(u)}{F(u)}
 =d+\sum_j\left(\frac{b_j}{1+b_ju}-b_j\right)
 =d-\sum_j\frac{b_j^2u}{1+b_ju}.
\]
Thus $\sum_{j\leq M}\frac{b_j^2u}{1+b_ju}\leq d$ for every finite $M$ and $u>0$. Letting $u\to\infty$ gives $\sum_j b_j\leq d$. Putting $\alpha:=d-\sum_j b_j\geq 0$, we obtain
\[
 F(u)=F(0)e^{\alpha u}\prod_j(1+b_ju)\in\mathcal L.
\]

Now take $0\leq b\leq c$ and $\xi\sim\mathcal N(0,I_N)$. Since $\E[e^{\sqrt{2(c-b)}\,\xi\cdot x}]=e^{(c-b)|x|^2}$, Fubini's theorem gives
\begin{equation}\label{eq:unweight}
 \int_{\R^N} e^{h\cdot x-b|x|^2}\,\mu(dx)
 =\E\!\left[F\bigl(q\bigl(h+\sqrt{2(c-b)}\,\xi\bigr)\bigr)\right],\qquad h\in\C^N.
\end{equation}
Here $X=\sqrt{2(c-b)}\,\xi$ is the Gaussian field of Section~\ref{subsec:gauss} for $V=\{1\}$ and $J_{11}=(c-b)I$ (since $C_e=I$, $P=Q_e=(I,0)$, and $(B_eu)_1=2(u_1,\ldots,u_N)$). The left-hand side of~\eqref{eq:unweight} is finite for real $h$, so Lemma~\ref{lem:avg} gives nonvanishing at $h=te_1$ for $\re t>0$. Reflection $x_1\mapsto -x_1$ gives evenness in $t$, whence $\LY_\mu(b)$ holds.
\end{proof}

\subsection{Proof of Theorem~\ref{thm:main}}
\begin{proof}[Proof of Theorem~\ref{thm:main}]
By (i), (iii), and Lemma~\ref{lem:weights}, $\Phi_i(w)=F_i(q(w))$ with $F_i\in\mathcal L$ for each $i\in V$. By (ii) and~\eqref{eq:bridge},
\[
 Z_{\nu,J}(h)=\E\!\left[\prod_{i\in V}F_i\bigl(q(h_i+X_i)\bigr)\right],\qquad h\in(\C^N)^V,
\]
which is finite for every real $h$. Lemma~\ref{lem:avg} implies that $Z_{\nu,J}$ is entire and nonzero on $\D^V$.

Now assume~\eqref{eq:mom} for some $\beta>\kappa:=\frac12\|A\|_{\op}\geq 0$. Then (i) holds with $\delta=\beta$. For real $h\in(\R^N)^V$, put $r_i:=|x_i|$ and $r:=(r_i)_{i\in V}$. By~\eqref{eq:max} and Cauchy--Schwarz,
\[
 x_i\cdot J_{ij}x_j
 \leq A_{ij}\sum_{\alpha=1}^N |x_i^{(\alpha)}|\,|x_j^{(\alpha)}|
 \leq A_{ij}r_ir_j,
\]
whence
\[
 U_J(x)\leq\frac12 r^{\mathsf T}Ar\leq\kappa\sum_{i\in V}|x_i|^2.
\]
Adding $h_i\cdot x_i\leq |h_i|\,|x_i|\leq (\beta-\kappa)|x_i|^2+|h_i|^2/(4(\beta-\kappa))$ yields
\[
 Z_{\nu,J}(h)
 \leq\prod_{i\in V}\left(e^{\frac{|h_i|^2}{4(\beta-\kappa)}}\int_{\R^N}e^{\beta|x|^2}\,\nu_i(dx)\right)
 <\infty,
\]
verifying (ii).
\end{proof}

\section{Proof of Lemma~\ref{lem:avg}}\label{sec:avg}
Write $\RR_d$ for the set of polynomials with real roots $d$ in $\R[t]$, and $\RR_d^*$ for those with $d$ distinct  real roots. Let $K$ be an open convex cone in a finite-dimensional real vector space $W$. For a polynomial $p$ of degree $d$ on $W$, write $p_d$ for its top homogeneous part of degree $d$. For a smooth function $f$ on $W$ and $v\in W$, define the directional derivative
\[
 (\partial_v f)(x):=\left.\frac{d}{dt}\right|_{t=0}f(x+tv).
\]

\subsection{Changing the direction}
\begin{fact}\label{fact:change}
Let $p$ be a real polynomial of degree $d\geq 0$ on $W$ such that $p_d(w)\neq 0$ for all $w\in K$, $v\in K$, and $p(x+tv)\in\RR_d$ for every $x\in W$.
\begin{enumerate}[{\rm (a)}]
 \item If $d\geq 1$, then $(\partial_v p_d)(w)\neq 0$ for every $w\in K$.
 \item If $p(x+tv)\in\RR_d^*$ for every $x\in W$, then $p(x+tw)\in\RR_d^*$ for every $x\in W$ and $w\in K$.
\end{enumerate}
\end{fact}

\begin{proof}
If $d=0$, (b) is trivial. Assume $d\geq 1$ and normalize $p_d(v)=1$. Fix $w\in K$. Writing $p=\sum_{k=0}^d p_k$ into homogeneous parts,
\[
 R^{-d}p(Rw+Rtv)
 =p_d(w+tv)+\sum_{k=0}^{d-1}R^{k-d}p_k(w+tv)
 \xrightarrow{R\to\infty}p_d(w+tv).
\]
Each $R^{-d}p(Rw+Rtv)$ is monic in $\RR_d$. By continuity of roots (if the limit had a nonreal root, Rouch\'e's theorem on a small disk disjoint from $\R$ would yield a nonreal root for large $R$),
\begin{equation}\label{eq:top}
 p_d(w+tv)=\prod_{j=1}^d(t+\lambda_j),\qquad \lambda_j\in\R.
\end{equation}
For $t\geq 0$, convexity of $K$ gives $w+tv\in K$, so $p_d(w+tv)\neq 0$. Thus $\lambda_j>0$ for all $1\leq j\leq d$. Differentiating $\log p_d(w+tv)$ at $t=0$ gives
\[
 \frac{(\partial_v p_d)(w)}{p_d(w)}
 =\left.\frac{d}{dt}\log p_d(w+tv)\right|_{t=0}
 =\sum_{j=1}^d\frac{1}{\lambda_j}>0,
\]
proving (a).

Now assume $p(x+tv)\in\RR_d^*$ for all $x\in W$. Fix $x\in W$ and $w\in K$, and write
\[
 p(x+aw+tv)=\prod_{j=1}^d\bigl(t-r_j(a)\bigr),\qquad r_1(a)<\cdots<r_d(a).
\]
By the implicit function theorem, each $r_j$ is continuous on $\R$. For $a\neq 0$, setting $t=as$ gives
\begin{align*}
 \prod_{j=1}^d\left(s-\frac{r_j(a)}{a}\right)
 &=a^{-d}p(x+aw+asv)\\
 &=p_d(w+sv)+\sum_{k=0}^{d-1}a^{k-d}p_k(a^{-1}x+w+sv)
 \xrightarrow{|a|\to\infty}\prod_{j=1}^d(s+\lambda_j).
\end{align*}
Set $\lambda_{\min}:=\min_{1\leq\ell\leq d}\lambda_\ell>0$. By continuity of roots, for $|a|$ sufficiently large,
\[
 \frac{r_j(a)}{a}\leq -\frac{\lambda_{\min}}{2},\qquad 1\leq j\leq d,
\]
and hence
\[
 \lim_{a\to+\infty}r_j(a)=-\infty,\qquad
 \lim_{a\to-\infty}r_j(a)=+\infty.
\]
By the intermediate value theorem, each $r_j$ has a zero $a_j\in\R$. Since $r_1(a)<\cdots<r_d(a)$ for all $a\in\R$, the $a_j$ are pairwise distinct, and
\[
 p(x+a_jw)=p(x+a_jw+0\cdot v)=0,\qquad 1\leq j\leq d.
\]
As $[a^d]p(x+aw)=p_d(w)\neq 0$, these account for all $d$ roots of $p(x+aw)$, so $p(x+aw)\in\RR_d^*$.
\end{proof}

\subsection{Real roots under a second-order differential operator}
For a linear map $B:\R^m\to W$, write $By:=\sum_{j=1}^m y_ju_j$ with $u_j:=Be_j$.

\begin{lemma}\label{lem:heat}
Let $p$ be a real polynomial of degree $d$ on $W$ such that $p_d\neq 0$ on $K$, $p(x+tv)\in\RR_d$ for all $x\in W$, and
\begin{equation}\label{eq:ball}
 v+Bb\in K\qquad(|b|\leq 1).
\end{equation}
Define
\[
 L:=\sum_{j=1}^m\partial_{u_j}^2-\partial_v^2,\qquad
 P_s:=e^{sL}p=\sum_{j=0}^{\lfloor d/2\rfloor}\frac{s^j}{j!}L^jp.
\]
Then $P_s(x+tw)\in\RR_d^*$ for all $s>0$, $x\in W$, and $w\in K$.
\end{lemma}

\begin{proof}
Taking $b=0$ in~\eqref{eq:ball} gives $v\in K$. Since $L$ lowers degree by at least $2$, $(P_s)_d=p_d\neq 0$ on $K$. By Fact~\ref{fact:change}(b), it suffices to show $P_s(x+tv)\in\RR_d^*$ for $s>0$ and $x\in W$.

We induct on $d$. For $d\leq 1$, $Lp=0$ and $P_s=p\in\RR_d^*$. Take $d\geq 2$, assume the result for degree $d-1$, and normalize $p_d(v)=1$.

\medskip\noindent\textbf{Critical points and derivative convention.}
By Rolle's theorem, $(\partial_v p)(x+tv)\in\RR_{d-1}$ for all $x\in W$, and $\partial_v p_d\neq 0$ on $K$ by Fact~\ref{fact:change}(a). Since $\partial_v$ commutes with $L$, $\partial_v P_s=e^{sL}(\partial_v p)$. By the induction hypothesis,
\begin{equation}\label{eq:der}
 (\partial_v P_s)(x+tw)\in\RR_{d-1}^*
 \qquad(s>0,\ x\in W,\ w\in K).
\end{equation}

Fix $x\in W$ and define $F:[0,\infty)\times\R^m\times\R\to\R$ by
\[
 F(s,y,t):=P_s(x+By+tv).
\]
For functions of $(s,y,t)\in[0,\infty)\times\R^m\times\R$, we denote partial derivatives with respect to the first scalar variable $s$, the second vector variable $y\in\R^m$, and the third scalar variable $t$ by
\[
 \partial_1 F,\qquad
 \nabla_y F=(\partial_{y_1}F,\ldots,\partial_{y_m}F),\qquad
 \Delta_y F=\sum_{j=1}^m\partial_{y_j}^2F,\qquad
 \partial_3 F.
\]
When a function $\rho(s,y)$ is substituted into the third slot, we distinguish differentiating the composite function from evaluating partial derivatives of $F$ at $(s,y,\rho(s,y))$:
\begin{align*}
 \partial_1\bigl(F(s,y,\rho(s,y))\bigr)\ &\text{ vs. }\ (\partial_1 F)\bigl(s,y,\rho(s,y)\bigr),\\
 \nabla_y\bigl(F(s,y,\rho(s,y))\bigr)\ &\text{ vs. }\ (\nabla_y F)\bigl(s,y,\rho(s,y)\bigr),
\end{align*}
and similarly for $\Delta_y$. Direct differentiation gives
\[
 (\partial_3 F)(s,y,t)=(\partial_v P_s)(x+By+tv),\qquad
 (\partial_{y_j}F)(s,y,t)=(\partial_{u_j}P_s)(x+By+tv),
\]
and $\partial_1 F(s,y,t)=(LP_s)(x+By+tv)$, whence
\begin{equation}\label{eq:pde}
 (\partial_1 F)(s,y,t)=(\Delta_y F)(s,y,t)-(\partial_3^2 F)(s,y,t).
\end{equation}

For $(s,y)\in[0,\infty)\times\R^m$, let
\[
 \rho_1(s,y)\leq\cdots\leq\rho_{d-1}(s,y)
\]
be the ordered roots of $t\mapsto(\partial_3 F)(s,y,t)$. They are continuous on $[0,\infty)\times\R^m$. By~\eqref{eq:der}, for $s>0$ they are strictly ordered, $(\partial_3^2 F)(s,y,\rho_k(s,y))\neq 0$, and hence each $\rho_k$ is $C^\infty$ on $(0,\infty)\times\R^m$ by the implicit function theorem.

\medskip\noindent\textbf{Slope bound.}
Fix $s>0$, $y\in\R^m$, and $1\leq k\leq d-1$. Write $\rho:=\rho_k$ and $\zeta:=(s,y,\rho(s,y))$. Differentiating $(\partial_3 F)(s,y,\rho(s,y))=0$ in $y$ gives
\[
 0=\nabla_y\bigl((\partial_3 F)(s,y,\rho(s,y))\bigr)
 =(\nabla_y\partial_3 F)(\zeta)+(\partial_3^2 F)(\zeta)\,\nabla_y\rho(s,y),
\]
so
\begin{equation}\label{eq:grad}
 (\nabla_y\partial_3 F)(\zeta)=-(\partial_3^2 F)(\zeta)\,\nabla_y\rho(s,y).
\end{equation}
For $|b|\leq 1$, define
\[
 g(a):=(\partial_3 F)\bigl(s,y+ab,\rho(s,y)+a\bigr)
 =(\partial_v P_s)\bigl(x+By+\rho(s,y)v+a(v+Bb)\bigr).
\]
By~\eqref{eq:ball} and~\eqref{eq:der}, $g\in\RR_{d-1}^*$ with $g(0)=0$, so $g'(0)\neq 0$. By the chain rule and~\eqref{eq:grad},
\[
 0\neq g'(0)
 =b\cdot(\nabla_y\partial_3 F)(\zeta)+(\partial_3^2 F)(\zeta)
 =(\partial_3^2 F)(\zeta)\bigl(1-b\cdot\nabla_y\rho(s,y)\bigr).
\]
Hence $1-b\cdot\nabla_y\rho(s,y)\neq 0$ for all $|b|\leq 1$. If $|\nabla_y\rho(s,y)|\geq 1$, setting
\[
 b:=\frac{\nabla_y\rho(s,y)}{|\nabla_y\rho(s,y)|^2}
\]
satisfies $|b|\leq 1$ and $1-b\cdot\nabla_y\rho(s,y)=0$, a contradiction. Therefore,
\begin{equation}\label{eq:slope}
 |\nabla_y\rho_k(s,y)|<1\qquad(s>0,\ y\in\R^m,\ 1\leq k\leq d-1).
\end{equation}

\medskip\noindent\textbf{Signs of the critical values.}
Put $\varepsilon_k:=(-1)^{d-k}$ and
\[
 M_k(s,y):=\varepsilon_k F\bigl(s,y,\rho_k(s,y)\bigr)\qquad(s\geq 0,\ y\in\R^m).
\]
At $s=0$, let $r_1\leq\cdots\leq r_d$ be the roots of $F(0,y,\cdot)$. By Rolle's theorem, $r_1\leq\rho_1(0,y)\leq r_2\leq\cdots\leq\rho_{d-1}(0,y)\leq r_d$, so
\begin{equation}\label{eq:init}
 M_k(0,y)
 =(-1)^{d-k}\prod_{\ell=1}^d\bigl(\rho_k(0,y)-r_\ell\bigr)
 =\prod_{\ell=1}^k\bigl(\rho_k(0,y)-r_\ell\bigr)\prod_{\ell=k+1}^d\bigl(r_\ell-\rho_k(0,y)\bigr)
 \geq 0.
\end{equation}

For $s>0$, keep $\rho:=\rho_k$ and $\zeta:=(s,y,\rho(s,y))$. Using the chain rule and $(\partial_3 F)(\zeta)=0$,
\begin{align*}
 \varepsilon_k\,\partial_1 M_k(s,y)
 &=\partial_1\bigl(F(s,y,\rho(s,y))\bigr)
 =(\partial_1 F)(\zeta)+(\partial_3 F)(\zeta)\,\partial_1\rho(s,y)
 =(\partial_1 F)(\zeta),\\
 \varepsilon_k\,\nabla_y M_k(s,y)
 &=\nabla_y\bigl(F(s,y,\rho(s,y))\bigr)
 =(\nabla_y F)(\zeta)+(\partial_3 F)(\zeta)\,\nabla_y\rho(s,y)
 =(\nabla_y F)(\zeta).
\end{align*}
Taking the divergence in $y$ and substituting~\eqref{eq:grad} gives
\begin{align*}
 \varepsilon_k\,\Delta_y M_k(s,y)
 &=\sum_{j=1}^m\partial_{y_j}\bigl((\partial_{y_j}F)(s,y,\rho(s,y))\bigr)\\
 &=\sum_{j=1}^m\Bigl((\partial_{y_j}^2 F)(\zeta)+(\partial_3\partial_{y_j}F)(\zeta)\,\partial_{y_j}\rho(s,y)\Bigr)\\
 &=(\Delta_y F)(\zeta)+(\nabla_y\partial_3 F)(\zeta)\cdot\nabla_y\rho(s,y)\\
 &=(\Delta_y F)(\zeta)-(\partial_3^2 F)(\zeta)\,|\nabla_y\rho(s,y)|^2.
\end{align*}
Combining with~\eqref{eq:pde},
\[
 \varepsilon_k(\partial_1-\Delta_y)M_k(s,y)
 =-(\partial_3^2 F)(\zeta)\bigl(1-|\nabla_y\rho(s,y)|^2\bigr).
\]
Since $(\partial_3 F)(s,y,t)=d\prod_{\ell=1}^{d-1}(t-\rho_\ell(s,y))$ and $\rho_1<\cdots<\rho_{d-1}$,
\[
 (\partial_3^2 F)(\zeta)=d\prod_{\ell\neq k}\bigl(\rho_k(s,y)-\rho_\ell(s,y)\bigr)
\]
has sign $(-1)^{d-1-k}=-\varepsilon_k$, so $-\varepsilon_k(\partial_3^2 F)(\zeta)=|(\partial_3^2 F)(\zeta)|>0$. By~\eqref{eq:slope},
\begin{equation}\label{eq:crit}
 (\partial_1-\Delta_y)M_k(s,y)
 =\bigl(1-|\nabla_y\rho_k(s,y)|^2\bigr)\,|(\partial_3^2 F)(\zeta)|>0.
\end{equation}

We claim that $M_k(s,y)>0$ for all $s>0$ and $y\in\R^m$. Fix $S>0$. By~\eqref{eq:slope}, the mean value theorem, and continuity up to $s=0$,
\[
 |\rho_k(s,y)|\leq\max_{0\leq r\leq S}|\rho_k(r,0)|+|y|\qquad(0\leq s\leq S,\ y\in\R^m).
\]
Hence $|M_k(s,y)|$ grows at most polynomially in $|y|$, uniformly on $[0,S]$. For $\delta>0$, set
\[
 u_\delta(s,y):=M_k(s,y)+\delta e^s\left(1+\sum_{j=1}^m\cosh y_j\right)\qquad(0\leq s\leq S,\ y\in\R^m).
\]
Since $\cosh y_j$ grows exponentially while $|M_k|$ grows at most polynomially, $u_\delta(s,y)\to+\infty$ as $|y|\to\infty$, uniformly in $s\in[0,S]$. Thus $u_\delta$ attains its global minimum on $[0,S]\times\R^m$ at some $(s_0,y_0)$. If $s_0>0$, then
\[
 \partial_1 u_\delta(s_0,y_0)\leq 0,\qquad \Delta_y u_\delta(s_0,y_0)\geq 0
 \quad\Longrightarrow\quad (\partial_1-\Delta_y)u_\delta(s_0,y_0)\leq 0,
\]
contradicting~\eqref{eq:crit} and
\[
 (\partial_1-\Delta_y)\!\left[e^s\left(1+\sum_{j=1}^m\cosh y_j\right)\right]=e^s>0.
\]
Hence $s_0=0$, so~\eqref{eq:init} gives
\[
 u_\delta(s,y)\geq u_\delta(0,y_0)\geq M_k(0,y_0)\geq 0.
\]
Letting $\delta\downarrow 0$ yields $M_k\geq 0$ on $[0,S]\times\R^m$. If $M_k(s_1,y_1)=0$ for some $s_1\in(0,S]$, then $(s_1,y_1)$ is a global minimum of $M_k$ on $[0,S]\times\R^m$, giving $(\partial_1-\Delta_y)M_k(s_1,y_1)\leq 0$, which contradicts~\eqref{eq:crit}. This proves the claim.

\medskip\noindent\textbf{Conclusion of the induction.}
Fix $s>0$ and set $y=0$, $\rho_0(s,0):=-\infty$, $\rho_d(s,0):=+\infty$. Since $F(s,0,t)=P_s(x+tv)$ is monic of degree $d$ and
\[
 (-1)^{d-k}F\bigl(s,0,\rho_k(s,0)\bigr)=M_k(s,0)>0,\qquad 1\leq k\leq d-1,
\]
the sign of $F(s,0,\cdot)$ alternates strictly across $\rho_0(s,0)<\rho_1(s,0)<\cdots<\rho_d(s,0)$. By the intermediate value theorem, each open interval $(\rho_{k-1}(s,0),\rho_k(s,0))$ ($1\leq k\leq d$) contains a root of $F(s,0,\cdot)$. Thus $P_s(x+tv)\in\RR_d^*$.
\end{proof}

\subsection{Proof of Lemma~\ref{lem:avg}}
\begin{proof}[Proof of Lemma~\ref{lem:avg}]
\textbf{Step 1: Polynomial $F_i$.}
Assume each $F_i$ is a polynomial. Set $W:=(\R^N)^V$,
\[
 K:=\{w\in W:w_i^{(1)}>|w_{i,\perp}|\ \forall\,i\in V\},\qquad
 (Tw)_i:=(-\ii w_i^{(1)},w_{i,\perp}),
\]
extending $T$ complex-linearly to $(\C^N)^V$. For $x,w\in W$,
\[
 \bigl(T(x+\ii w)\bigr)_i=\bigl(w_i^{(1)}-\ii x_i^{(1)},\,x_{i,\perp}+\ii w_{i,\perp}\bigr)
 \quad\Longrightarrow\quad T(W+\ii K)=\D^V.
\]
Put $p(z):=f(Tz)$ and $d:=\deg p$. We claim
\begin{equation}\label{eq:lines}
 p(x+tw)\in\RR_d,\qquad p_d(w)\neq 0,\qquad \forall\,x\in W,\ w\in K.
\end{equation}
Indeed, each nonconstant factor of $p(x+tw)$ has the form ($b>0$)
\[
 g(t):=1+b\,q\bigl((T(x+tw))_i\bigr)
 =1+b\Bigl(-\bigl(x_i^{(1)}+tw_i^{(1)}\bigr)^2+\bigl|x_{i,\perp}+tw_{i,\perp}\bigr|^2\Bigr),
\]
which satisfies
\[
 [t^2]g=b\bigl(|w_{i,\perp}|^2-(w_i^{(1)})^2\bigr)<0,\qquad
 g\bigl(-x_i^{(1)}/w_i^{(1)}\bigr)=1+b\bigl|x_{i,\perp}-(x_i^{(1)}/w_i^{(1)})w_{i,\perp}\bigr|^2\geq 1.
\]
By the intermediate value theorem, each $g$ has two distinct real roots, proving~\eqref{eq:lines}.

Fix $e=(i,j)$ with $A_{ij}>0$ and set $u_{e,\alpha}:=B_ee_\alpha$ ($1\leq\alpha\leq 2N$). For $b\in\R^{2N-1}$ with $|b|\leq 1$, put $\tilde b:=(1,b)\in\R^{2N}$. Since $PP^{\mathsf T}=Q_eQ_e^{\mathsf T}=I$ and $(P\tilde b)_1=(Q_e\tilde b)_1=1$,
\[
 1+|(P\tilde b)_\perp|^2=|P\tilde b|^2\leq |\tilde b|^2=1+|b|^2\leq 2
 \quad\Longrightarrow\quad |(P\tilde b)_\perp|\leq 1=(P\tilde b)_1,
\]
and similarly $|(Q_e\tilde b)_\perp|\leq 1=(Q_e\tilde b)_1$. By the triangle inequality (which also covers $i=j$),
\[
 u_{e,1}+\sum_{\alpha=2}^{2N}b_\alpha u_{e,\alpha}=B_e(1,b)\in\overline K\qquad(|b|\leq 1).
\]
Fix $w_0\in K$. For $\epsilon>0$, set $v_{e,\epsilon}:=u_{e,1}+\epsilon w_0$; then $v_{e,\epsilon}+\sum_{\alpha=2}^{2N}b_\alpha u_{e,\alpha}\in K$ for all $|b|\leq 1$. Define
\[
 L_{e,\epsilon}:=\sum_{\alpha=2}^{2N}\partial_{u_{e,\alpha}}^2-\partial_{v_{e,\epsilon}}^2,\qquad
 L_e:=L_{e,0}=\sum_{\alpha=2}^{2N}\partial_{u_{e,\alpha}}^2-\partial_{u_{e,1}}^2.
\]
For $s>0$, Lemma~\ref{lem:heat} and continuity of roots (with fixed leading coefficient $p_d(w)\neq 0$) give
\[
 \RR_d^*\ni\bigl(e^{sL_{e,\epsilon}}p\bigr)(x+tw)
 \xrightarrow{\epsilon\downarrow 0}\bigl(e^{sL_e}p\bigr)(x+tw)\in\RR_d.
\]
Hence every $e^{sL_e}$ ($s>0$) preserves~\eqref{eq:lines}.

For any polynomial $\psi$ on $(\C^N)^V$, $u\in(\C^N)^V$, $\sigma\in\R$, and $\xi\sim\mathcal N(0,1)$, Taylor's formula and $\E[\xi^{2k}]=(2k)!/(2^k k!)$, $\E[\xi^{2k+1}]=0$ yield
\[
 \E\bigl[\psi(z+\sigma\xi u)\bigr]
 =\sum_{n=0}^{\deg \psi}\frac{\sigma^n\E[\xi^n]}{n!}(\partial_u^n \psi)(z)
 =\sum_{k=0}^{\lfloor\deg \psi/2\rfloor}\frac{(\sigma^2/2)^k}{k!}(\partial_u^{2k}\psi)(z)
 =\bigl(e^{\frac12\sigma^2\partial_u^2}\psi\bigr)(z).
\]
Since $(T^{-1}w)_k=(\ii w_k^{(1)},w_{k,\perp})$ and $(Pu)_1=(Q_eu)_1=u_1$, we have
\[
 T^{-1}u_{e,1}=\ii u_{e,1},\qquad T^{-1}u_{e,\alpha}=u_{e,\alpha}\quad(2\leq\alpha\leq 2N),
\]
whence $\partial_{T^{-1}u_{e,1}}^2=-\partial_{u_{e,1}}^2$ and $\partial_{T^{-1}u_{e,\alpha}}^2=\partial_{u_{e,\alpha}}^2$ for $\alpha\geq 2$. Averaging over the independent scalar Gaussians $\xi_e^{(\alpha)}$ in $T^{-1}X=\sum_e\sqrt{A_{ij}/2}\sum_{\alpha=1}^{2N}\xi_e^{(\alpha)}(T^{-1}u_{e,\alpha})$ gives
\begin{equation}\label{eq:operator}
 \E\bigl[f(Tz+X)\bigr]=\E\bigl[p(z+T^{-1}X)\bigr]
 =\left(\prod_{e=(i,j):\,A_{ij}>0}e^{A_{ij}L_e/4}\right)p(z).
\end{equation}
Thus $\E[f(T(x+tw)+X)]\in\RR_d$ for all $x\in W$, $w\in K$. Evaluating at $t=\ii$ gives $\E[f(T(x+\ii w)+X)]\neq 0$, proving nonvanishing on $\D^V=T(W+\ii K)$.

\medskip\noindent\textbf{Step 2: General $F_i\in\mathcal L$.}
For each $F(u)=Ce^{\alpha u}\prod_j(1+b_ju)\in\mathcal L$, set
\[
 F_m(u):=C\left(1+\frac{\alpha u}{m}\right)^m\prod_{j\leq m}(1+b_ju)\xrightarrow{m\to\infty} F(u),
\]
where $\prod_{j\leq m}$ takes all factors once $m$ exceeds their number. Since $|1+\alpha u/m|\leq e^{\alpha|u|/m}$ and $|1+b_ju|\leq 1+b_j|u|$, we have $|F_m(u)|\leq F(|u|)$ for all $u\in\C$.

Put $f_m(z):=\prod_{i\in V}(F_i)_m(q(z_i))$. Fix $H>0$ and let $|h_i^{(\alpha)}|\leq H$ for all $i,\alpha$. Define $\sigma_i^{(\alpha)}:=1$ if $X_i^{(\alpha)}\geq 0$ and $-1$ otherwise. Then
\[
 |q(h_i+X_i)|
 =\left|\sum_{\alpha=1}^N\bigl(h_i^{(\alpha)}+X_i^{(\alpha)}\bigr)^2\right|
 \leq\sum_{\alpha=1}^N\bigl(|X_i^{(\alpha)}|+H\bigr)^2
 =q(X_i+H\sigma_i),
\]
and monotonicity of $F_i$ on $[0,\infty)$ gives
\[
 |f_m(h+X)|
 \leq\prod_{i\in V}F_i\bigl(|q(h_i+X_i)|\bigr)
 \leq f(X+H\sigma)
 \leq\sum_{\tau\in\{\pm 1\}^{N|V|}}f(X+H\tau).
\]
The right-hand side is integrable by hypothesis. By dominated convergence (and Cauchy's integral formula), $g_m(h):=\E[f_m(h+X)]$ converges locally uniformly on $(\C^N)^V$ to the entire function $g(h):=\E[f(h+X)]$.

Fix $h_0:=(e_1,\ldots,e_1)\in\D^V$ and any $h_1\in\D^V$. By convexity of $\D^V$, $\Omega:=\{\zeta\in\C:(1-\zeta)h_0+\zeta h_1\in\D^V\}$ is a connected open set containing $0$ and $1$. On $\Omega$, the nonvanishing functions $\zeta\mapsto g_m((1-\zeta)h_0+\zeta h_1)$ converge locally uniformly to $\zeta\mapsto g((1-\zeta)h_0+\zeta h_1)$, which is positive at $\zeta=0$. By Hurwitz's theorem, $g(h_1)\neq 0$.
\end{proof}

\section{Proofs of the corollaries}\label{sec:cor}
\begin{proof}[Proof of Corollary~\ref{cor:sphere}]
Each $\omega_i$ is radial and supported on $\{|x|=R_i\}$, so~\eqref{eq:mom} holds for all $\beta>0$. Set $\lambda:=N/2-1\geq 0$ and let $0<j_{\lambda,1}<j_{\lambda,2}<\cdots$ be the positive zeros of $J_\lambda$. By the Bessel identities~\cite[Sections 10.21, 10.27, 10.32]{DLMF}, for every $t\in\C$,
\begin{equation}\label{eq:bessel}
 \int_{\R^N} e^{tx_1-c_i|x|^2}\,\omega_i(dx)
 =e^{-c_iR_i^2}\Gamma(\lambda+1)\left(\frac{2}{R_it}\right)^\lambda I_\lambda(R_it)
 =e^{-c_iR_i^2}\prod_{k=1}^\infty\left(1+\frac{R_i^2t^2}{j_{\lambda,k}^2}\right).
\end{equation}
Since $\sum_{k=1}^\infty j_{\lambda,k}^{-2}=(4(\lambda+1))^{-1}<\infty$, the product converges locally uniformly and vanishes only at $t=\pm\ii j_{\lambda,k}/R_i\in\ii\R$. Hence $\LY_{\omega_i}(c_i)$ holds for every $i\in V$, and Theorem~\ref{thm:main} applies.
\end{proof}

\begin{proof}[Proof of Corollary~\ref{cor:radial}]
Normalize each $\mu_{ik}$ to a probability measure. Put $\widetilde V:=\{(i,k):i\in V,\ 1\leq k\leq m_i\}$. For $a=(i,k)$, $b=(j,l)$ in $\widetilde V$, set
\[
 \widetilde J_{ab}:=J_{ij},\qquad
 \widetilde h_a:=h_i,\qquad
 x_i:=\sum_{k=1}^{m_i}y_{ik}.
\]
Then $\widetilde J$ satisfies~\eqref{eq:max} and
\[
 U_{\widetilde J}(y)=U_J(x),\qquad
 \widetilde h\cdot y=h\cdot x,\qquad
 \widetilde c_a:=\frac12\sum_{b\in\widetilde V}\widetilde J_{ab}^{(1)}=C_i.
\]

Let $y_{ik}\sim\mu_{ik}$ be independent and let $\epsilon_{ik}\in\{\pm 1\}$ be independent uniform signs, independent of $y$. Since $\E_\epsilon[\epsilon_{ik}\epsilon_{il}]=\1_{\{k=l\}}$,
\[
 \E_\epsilon\!\left[\sum_{i\in V}\left|\sum_{k=1}^{m_i}\epsilon_{ik}y_{ik}\right|^2\right]
 =\sum_{i\in V}\sum_{k=1}^{m_i}|y_{ik}|^2=|y|^2.
\]
By Jensen's inequality, Tonelli's theorem, and radial symmetry ($-y_{ik}\stackrel{d}{=}y_{ik}$),
\begin{align*}
 \E\!\left[e^{\beta|y|^2}\right]
 &\leq\E\E_\epsilon\!\left[\exp\!\left(\beta\sum_{i\in V}\left|\sum_{k=1}^{m_i}\epsilon_{ik}y_{ik}\right|^2\right)\right]
 =\E_\epsilon\E\!\left[\exp\!\left(\beta\sum_{i\in V}\left|\sum_{k=1}^{m_i}\epsilon_{ik}y_{ik}\right|^2\right)\right]\\
 &=\E\!\left[e^{\beta|x|^2}\right]
 =\prod_{i\in V}\int_{\R^N} e^{\beta|x|^2}\,\nu_i(dx)<\infty.
\end{align*}
In particular, $\E[e^{\beta|y_{ik}|^2}]<\infty$ for all $(i,k)\in\widetilde V$.

For any real $g\in(\R^N)^{\widetilde V}$, put $\kappa:=\frac12\|A\|_{\op}<\beta$. Then $U_{\widetilde J}(y)=U_J(x)\leq\kappa|x|^2$ and $g\cdot y\leq(\beta-\kappa)|y|^2+|g|^2/(4(\beta-\kappa))$, whence
\[
 e^{U_{\widetilde J}(y)+g\cdot y}
 \leq e^{\frac{|g|^2}{4(\beta-\kappa)}}e^{\beta\max\{|x|^2,|y|^2\}}
 \leq e^{\frac{|g|^2}{4(\beta-\kappa)}}\bigl(e^{\beta|x|^2}+e^{\beta|y|^2}\bigr).
\]
Taking expectations yields $Z_{\mu,\widetilde J}(g)<\infty$. Together with~\eqref{eq:testweight}, Theorem~\ref{thm:main} applies to $(\mu,\widetilde J)$: $Z_{\mu,\widetilde J}$ is entire and nonzero on $\D^{\widetilde V}$. Restricting to $g=\widetilde h$ gives $Z_{\nu,J}(h)=Z_{\mu,\widetilde J}(\widetilde h)\neq 0$ for every $h\in\D^V$. The final assertion follows from Lemma~\ref{lem:weights}.
\end{proof}

\section*{Acknowledgments}
This research was partially supported by the National Natural Science Foundation of China (No.~12271284 and No.~12226001).
The author thanks Professor Jianping Jiang for suggesting the problem studied in the paper and for useful discussions.

\medskip\noindent\textbf{Formal verification.}
All results in this paper---Theorem~\ref{thm:main} (including the strict and endpoint Gaussian moment criteria), Corollaries~\ref{cor:sphere} and~\ref{cor:radial}, Lemmas~\ref{lem:avg}--\ref{lem:heat}, Fact~\ref{fact:change}, and the sharpness counterexamples in Proposition~\ref{prop:sharp}---have been formally verified in Lean~4 (v4.32.0) using Mathlib, relying only on the standard axioms and without \texttt{sorry}. The complete formalization and verification scripts are publicly available at \url{https://github.com/Lofty-Universe/multicomponent-lee-yang-lean}.

\medskip\noindent\textbf{Use of AI.}
The author acknowledges the use of ChatGPT as an auxiliary tool in proof development.
The author takes full responsibility for the content.

\medskip\noindent\textbf{Independent work.}
The main result of~\cite{Liu26} is the case $R_i=1$ and $J_{ij}=A_{ij}I$ of our Corollary~\ref{cor:sphere}. The author proved the Lee--Yang theorem for the classical $O(N)$ model on finite graphs independently of~\cite{Liu26}.

\bibliographystyle{abbrv}
\bibliography{reference}
\clearpage
\appendix
\section{Sharpness of Theorem~\ref{thm:main}}\label{sec:sharp}

\begin{proposition}\label{prop:sharp}
Parts \textup{(a)}--\textup{(c)} hold for every $N\geq 2$. In \textup{(a)} and \textup{(b)}, fix $0\leq\theta<1$ and take all single-spin measures to be uniform on $\mathbb S^{N-1}$.
\begin{enumerate}[{\rm (a)}]
 \item\label{part:coupling} There is a two-site interaction with $J_{11}=J_{22}=0$ and $A_{ij}\geq\theta\max_{2\leq\alpha\leq N}|J_{ij}^{(\alpha)}|$ for all $i,j$ such that $Z_{\nu,J}$ has a zero in $\D^2$.
 \item\label{part:field} For one spin with $J=0$, there is a zero with $\re h_1>\theta|\im h_\perp|$.
 \item\label{part:moment} Let $A$ be any real symmetric matrix with nonnegative entries and $\kappa=\frac12\|A\|_{\op}>0$. For every $0<\beta<\kappa$, there are nonzero finite positive radial measures $\nu_i$ satisfying~\eqref{eq:mom} and $\LY_{\nu_i}(c)$ for every $c\geq 0$, yet
 \[
  Z_{\nu,J}(0)=+\infty\qquad\text{for } J^{(1)}=\cdots=J^{(N)}=A.
 \]
 \item\label{part:shell} There is a fixed dimension $N\geq 2$ such that for every $\Lambda\geq 0$ there exist a radial probability measure $\nu_\Lambda$ supported in the closed unit ball of $\R^N$ and a one-site diagonal interaction $J_\Lambda$ satisfying
 \[
  \LY_{\nu_\Lambda}(c)\quad(0\leq c\leq \Lambda),\qquad
  J_\Lambda^{(1)}-\max_{2\leq\alpha\leq N}|J_\Lambda^{(\alpha)}|=2,
 \]
 yet $Z_{\nu_\Lambda,J_\Lambda}(te_1)=0$ for some $t\in\C$ with $\re t>0$.
\end{enumerate}
\end{proposition}

\begin{proof}
For (a) and (b), let $\omega$ be uniform on $\mathbb S^{N-1}$ and choose $\rho>1$ with $\theta\rho<1$. Compact support gives (i) and (ii), and~\eqref{eq:bessel} gives $\LY_\omega(c)$ for every $c\geq 0$.

\medskip\noindent\textbf{(a) The coupling bound.}
Take two spins $x,y$ with interaction
\[
 U_s(x,y)=sB(x,y),\qquad B(x,y)=x_1y_1+\rho x_2y_2,\qquad s>0.
\]
The only nonzero blocks are $J_{12}=J_{21}=\operatorname{diag}(s,s\rho,0,\ldots,0)$, so the weakened bound holds. Write $Z_s$ for the partition function and let
\[
 d\pi_0\propto e^{4(x_1+y_1)}\,d(\omega\times\omega),\qquad
 d\pi_s\propto e^{sB}\,d\pi_0
\]
be probability measures. The bound
\[
 B(x,y)\leq \rho-\frac{\rho-1}{2}\bigl(2-x_2^2-y_2^2\bigr)
\]
follows from $2x_jy_j\leq x_j^2+y_j^2$. Since $B(e_2,e_2)=\rho$ and $\pi_0$ has full support, for every $\varepsilon>0$,
\[
 \pi_s(B\leq \rho-\varepsilon)
 \leq\frac{e^{-s\varepsilon/2}}{\pi_0(B>\rho-\varepsilon/2)}
 \longrightarrow 0\qquad(s\to\infty).
\]
Thus $|x_2|\to 1$ in $\pi_s$-probability and $\E_{\pi_s}[\cos(\pi x_2)]\to-1$. By simultaneous reflection of $x_2$ and $y_2$,
\[
 \frac{Z_s(4e_1+\ii te_2,4e_1)}{Z_s(4e_1,4e_1)}
 =\E_{\pi_s}[\cos(tx_2)]\qquad(t\in\R).
\]
For large $s$ this continuous function is positive at $0$ and negative at $\pi$. Hence it vanishes at some $t\in(0,\pi)$, and both fields lie in $\D$ since $\pi<4$.

\medskip\noindent\textbf{(b) The field domain.}
Take one spin with $J=0$. For $j=j_{N/2-1,1}$, put
\[
 h=\frac{j}{\sqrt{\rho^2-1}}(e_1+\ii\rho e_2).
\]
Then $\re h_1=|\im h_\perp|/\rho>\theta|\im h_\perp|$ and $q(h)=-j^2=q(\ii j e_1)$. By Lemma~\ref{lem:weights} and~\eqref{eq:bessel}, $Z_\omega(h)=Z_\omega(\ii j e_1)=0$.

\medskip\noindent\textbf{(c) The Gaussian moment.}
Take $J^{(1)}=\cdots=J^{(N)}=A$ and, at every site, set
\[
 b=\frac{\beta+\kappa}{2},\qquad \nu_i(dx)=e^{-b|x|^2}\,dx.
\]
Since $b>\beta$, we have $\int e^{\beta|x|^2}\,\nu_i(dx)=(\pi/(b-\beta))^{N/2}<\infty$. For every $c\geq 0$ and $t\in\C$, the Gaussian transform converges absolutely and satisfies
\[
 \int_{\R^N} e^{tx_1-c|x|^2}\,\nu_i(dx)
 =\left(\frac{\pi}{b+c}\right)^{N/2}\exp\!\left(\frac{t^2}{4(b+c)}\right)\neq 0.
\]
For a single site with $A=(2\kappa)$, we have
\[
 Z_{\nu,J}(0)=\int_{\R^N} e^{(\kappa-b)|x|^2}\,dx=+\infty
\]
because $b<\kappa$. For general $A$, let $\lambda_1\geq\cdots\geq\lambda_{|V|}$ be its eigenvalues. Since $|v^{\mathsf T}Av|\leq w^{\mathsf T}Aw$ for $w_i=|v_i|$, the Rayleigh quotient gives $\lambda_1=\|A\|_{\op}=2\kappa$. An orthogonal change of site variables in each spin component now gives, by Tonelli's theorem,
\[
 Z_{\nu,J}(0)=\prod_{\ell=1}^{|V|}\int_{\R^N}e^{(\lambda_\ell/2-b)|y|^2}\,dy=+\infty,
\]
since the first factor is precisely the one-site integral.

\medskip\noindent\textbf{(d) The range of test weights.}
Fix $m\geq 1$ with $2\sqrt m/(5e^3)>48$ (e.g., $m=10^8$), and then choose an integer $n>10m$ sufficiently large (specified below), both independent of $\Lambda\geq 0$. Set
\[
 k:=n^2,\qquad N:=2k+3,\qquad r=r(u):=1-\frac{u}{n},\qquad
 \lambda:=\sigma_1+\int_0^m r\,\sigma_r\,du,
\]
where $\sigma_r$ is uniform probability on $r\mathbb S^{N-1}$. Given $\Lambda\geq 0$, put
\[
 R:=(1+2\Lambda)^{-1/2}\in(0,1],\qquad
 J_\Lambda:=I+\frac{k}{R^2}\operatorname{diag}(1,-1,\ldots,-1).
\]
Sample $x$ with law proportional to $e^{(k-R^2)|x|^2/2}\,\lambda(dx)$ and let $\nu_\Lambda$ be the law of $y=Rx$. Then $\nu_\Lambda$ is radial, supported in $\{|y|\leq R\}\subset\{|y|\leq 1\}$, and since $k/R^2\geq 1$,
\[
 J_\Lambda^{(1)}-\max_{2\leq\alpha\leq N}|J_\Lambda^{(\alpha)}|=\left(1+\frac{k}{R^2}\right)-\left(\frac{k}{R^2}-1\right)=2.
\]

The weight required by Theorem~\ref{thm:main} is $c_1=(1+k/R^2)/2>\Lambda$. By Lemma~\ref{lem:weights}, it suffices to verify the free test at $c=\Lambda$. Using $y=Rx$ and $R^2(1+2\Lambda)=1$,
\[
 \left(\frac{k-R^2}{2}-\Lambda R^2\right)|x|^2=\frac{k-1}{2}|x|^2,\qquad
 U_{J_\Lambda}(Rx)+\frac{k-R^2}{2}|x|^2=kx_1^2.
\]
Hence, up to positive normalization constants, the two relevant laws in $x$ are
\begin{equation}\label{eq:base}
 d\eta\propto e^{(k-1)|x|^2/2}\,d\lambda\quad\text{(free test at }c=\Lambda\text{)},\qquad
 d\pi\propto e^{kx_1^2}\,d\lambda\quad\text{(interacting law)},
\end{equation}
both independent of $\Lambda$, with the field scaled by $R$.

\medskip\noindent\textit{Moment criterion.}
For bounded symmetric real $Y$, set
\[
 P_Y(z):=\E\bigl[\cos(\sqrt z\,Y)\bigr]=\sum_{\ell=0}^\infty\frac{(-z)^\ell}{(2\ell)!}\E[Y^{2\ell}],
\]
which satisfies $|P_Y(z)|\leq e^{\|Y\|_\infty\sqrt{|z|}}$ and $P_Y(0)=1$. By Hadamard factorization,
\begin{equation}\label{eq:genus}
 P_Y(z)=\prod_j\left(1-\frac{z}{a_j}\right),\qquad \sum_j|a_j|^{-1}<\infty.
\end{equation}
Equating the $z^2$-coefficients of $\log P_Y(z)$ from the series and from~\eqref{eq:genus} yields
\begin{equation}\label{eq:fourth}
 \frac{\E Y^4-3(\E Y^2)^2}{24}=-\frac12\sum_j a_j^{-2}.
\end{equation}
Thus if $\E[e^{tY}]=P_Y(-t^2)$ has only imaginary zeros, then every $a_j>0$ and $\E Y^4-3(\E Y^2)^2\leq 0$.

\medskip\noindent\textit{The interacting zero.}
Under $\sigma_r$ on $r\mathbb S^{2k+2}$, $x_1$ has density proportional to $r^{-1}(1-x_1^2/r^2)_+^k$, where $v_+:=\max\{v,0\}$. The factor $r^{-1}$ cancels $r$ in $\lambda$. Thus under $\pi$, $Y:=\sqrt n\,x_1$ has density proportional to
\[
 g(y):=K(0,y)+\int_0^m K(u,y)\,du,\qquad
 K(u,y):=e^{ny^2}\left(1-\frac{y^2}{nr^2}\right)_+^{n^2}.
\]
Since $n>10m$, on $[0,m]$ we have $0.9<r\leq 1$, $r^{-4}<2$, and
\[
 2u\leq n(r^{-2}-1)=\frac{u(1+r)}{r^2}\leq 3u.
\]
Using $\log(1-v)\leq -v-v^2/2$ ($0\leq v<1$) and $\log(1-v)\geq -v-v^2$ ($0\leq v\leq 1/2$, valid for $|y|\leq 1$ since $y^2/(nr^2)<1/2$), we get for all $u\in[0,m]$:
\[
 K(u,y)\leq e^{-2uy^2-y^4/2}\quad(y\in\R),\qquad
 K(u,y)\geq e^{-3uy^2-2y^4}\quad(|y|\leq 1).
\]
Set $M_j:=\int_\R y^j g(y)\,dy$. Keeping only the shell on $|y|\leq 1/(2\sqrt m)$ (where $3uy^2+2y^4\leq\frac34+\frac{1}{8m}<1$) and only $u=0$ on $|y|\leq 1$ gives
\[
 M_0\geq\int_{-1/(2\sqrt m)}^{1/(2\sqrt m)}\int_0^m e^{-1}\,du\,dy=\frac{\sqrt m}{e},\qquad
 M_4\geq\int_{-1}^1 y^4 e^{-2}\,dy=\frac{2}{5e^2}.
\]
Since $\int_0^m e^{-2uy^2}\,du=(1-e^{-2my^2})/(2y^2)\leq 1/(2y^2)$, we have $y^2g(y)\leq(y^2+\frac12)e^{-y^4/2}$, bounded by $\frac32$ on $|y|\leq 1$ and by $\frac32|y|^3e^{-y^4/2}$ on $|y|\geq 1$:
\[
 M_2\leq 2\int_0^1\frac32\,dy+2\int_1^\infty\frac32 y^3 e^{-y^4/2}\,dy
 =3+\frac32 e^{-1/2}<4.
\]
Hence
\[
 M_0M_4\geq\frac{2\sqrt m}{5e^3}>48>3M_2^2
 \quad\Longrightarrow\quad
 \E_\pi[Y^4]-3(\E_\pi[Y^2])^2=\frac{M_0M_4-3M_2^2}{M_0^2}>0.
\]
By~\eqref{eq:fourth} and evenness, $\E_\pi[e^{tY}]=Z_{\nu_\Lambda,J_\Lambda}((\sqrt n/R)te_1)/Z_{\nu_\Lambda,J_\Lambda}(0)$ has a zero in $\re t>0$.

\medskip\noindent\textit{The free test.}
Let $G,F$ be $P_{x_1}$ under $\sigma_1,\eta$. By~\eqref{eq:bessel} with Bessel order $k+1/2$ and $t=\ii\sqrt z$, together with~\eqref{eq:base},
\[
 G(z)=\prod_{j=1}^\infty\left(1-\frac{z}{\gamma_j}\right),\qquad \gamma_j:=j_{k+1/2,j}^2,\qquad
 F(z)=\frac{G(z)+\int_0^m p(u)G(r^2z)\,du}{1+\int_0^m p(u)\,du},
\]
where $p(u):=re^{-(k-1)(1-r^2)/2}$. Substituting $w=1-r^2$ ($r\,du=\frac n2\,dw$) gives
\[
 \int_0^m p(u)\,du=\frac n2\int_0^{1-r(m)^2}e^{-(k-1)w/2}\,dw<\frac{n}{k-1}<1.
\]
For $\re z\leq 0$ and $0<r\leq 1$, $|1-r^2z/\gamma_j|\leq|1-z/\gamma_j|$, so $|G(r^2z)|\leq|G(z)|$, whence
\begin{equation}\label{eq:left}
 F(z)\neq 0\quad(\re z\leq 0),\qquad
 0<F(-t)\leq G(-t)\quad(t>0).
\end{equation}

Put $W(\tau):=\tau^{k+1}G(\tau^2)$. Since $W(\tau)$ is a nonzero multiple of $\sqrt\tau\,J_{k+1/2}(\tau)$,
\[
 W''(\tau)+\left(1-\frac{k(k+1)}{\tau^2}\right)W(\tau)=0\qquad(\tau>0).
\]
By ODE uniqueness, $W$ and $W'$ never vanish together on $(0,\infty)$, so all positive zeros of $G$ are simple and $W(\tau)\neq 0$ whenever $W'(\tau)=0$. Fix $\tau>0$ with $W'(\tau)=0$ and define
\[
 h(u):=\frac{W(r\tau)}{W(\tau)},\quad
 f(u):=\frac{p(u)}{r^{k+1}}=r^{-k}e^{-(k-1)(1-r^2)/2},\quad
 \frac{F(\tau^2)}{G(\tau^2)}=\frac{1+\int_0^m f(u)h(u)\,du}{1+\int_0^m p(u)\,du}.
\]
On $[0,m]$, since $1-r^2\leq 2u/n$ and $r>2/3$,
\[
 0<(\log f)'(u)=\frac{k(1-r^2)+r^2}{nr}\leq 3u+1
 \quad\Longrightarrow\quad 1=f(0)\leq f(u)\leq f(m)\leq e^{2m^2}.
\]

Since $r'=-1/n$ and $k=n^2$, the ODE for $W$ becomes, on $[0,n)$,
\begin{equation}\label{eq:osc}
 h''(u)+n\bigl(a-d(u)\bigr)h(u)=0,\qquad
 a:=\frac{\tau^2-k(k+1)}{n^3},\qquad
 d(u):=\left(1+\frac1k\right)n(r^{-2}-1).
\end{equation}
Here $h(0)=1$, $h'(0)=0$, $d(0)=0$, $d'(u)=2(1+1/k)r^{-3}\geq 2$, and as $u\uparrow n$ ($r\downarrow 0$) we have $h=O(r^{k+1})$, $h'=O(r^k)$, $dh^2=O(r^{2k})\to 0$. Thus $E:=h'^2/n+(a-d)h^2$ satisfies
\[
 E(0)=a,\qquad \lim_{u\uparrow n}E(u)=0,\qquad E'=-d'h^2\leq -2h^2,
\]
whence
\[
 0<2\int_0^n h(u)^2\,du\leq a.
\]
Since $h'(0)=\lim_{u\uparrow n}h'(u)=0$ and $h'\not\equiv 0$, $|h'|$ attains its maximum at some $u_0\in(0,n)$, where $h''(u_0)=0$ and hence $(a-d(u_0))h(u_0)=0$ by~\eqref{eq:osc}. Therefore
\[
 \frac{h'(u_0)^2}{n}=E(u_0)\leq E(0)=a
 \quad\Longrightarrow\quad \|h'\|_\infty\leq\sqrt{na}.
\]

Set $\delta:=\sqrt a\,n^{-1/3}$ and $I_0:=\{u\in[0,m]:|a-d(u)|<\delta\}$. Since $d'\geq 2$, $|I_0|\leq\delta$. If $I_0\neq\varnothing$, then
\[
 a<d(m)+\delta\leq 4m+\sqrt a\leq 4m+\frac{a+1}{2}
 \quad\Longrightarrow\quad a\leq 9m.
\]
By Cauchy--Schwarz,
\[
 \left|\int_{I_0}f(u)h(u)\,du\right|
 \leq f(m)\sqrt{|I_0|\int_0^n h(u)^2\,du}
 \leq f(m)\sqrt{\frac{\delta a}{2}}
 \leq f(m)(9m)^{3/4}n^{-1/6}.
\]
The complement $[0,m]\setminus I_0$ consists of at most two intervals $J=[\alpha,\beta]$, on each of which $a-d$ has constant sign and $|a-d|\geq\delta$. Put $\varphi:=f/(a-d)$. Then $|\varphi|\leq f(m)/\delta$. Since $\frac{d}{du}(a-d)^{-1}=d'/(a-d)^2>0$ and $(a-d(\beta))^{-1},(a-d(\alpha))^{-1}$ share the same sign in $[-1/\delta,1/\delta]$,
\begin{align*}
 \int_\alpha^\beta|\varphi'(u)|\,du
 &\leq\int_\alpha^\beta\left(\frac{f'(u)}{\delta}+f(m)\frac{d'(u)}{(a-d(u))^2}\right)du\\
 &=\frac{f(\beta)-f(\alpha)}{\delta}+f(m)\left(\frac{1}{a-d(\beta)}-\frac{1}{a-d(\alpha)}\right)
 \leq\frac{2f(m)}{\delta}.
\end{align*}
By~\eqref{eq:osc} and integration by parts,
\begin{align*}
 \left|\int_\alpha^\beta f(u)h(u)\,du\right|
 &=\frac1n\left|\int_\alpha^\beta \varphi(u)h''(u)\,du\right|
 =\frac1n\left|\bigl[\varphi(u)h'(u)\bigr]_\alpha^\beta-\int_\alpha^\beta \varphi'(u)h'(u)\,du\right|\\
 &\leq\frac{\|h'\|_\infty}{n}\cdot\frac{4f(m)}{\delta}
 =4f(m)n^{-1/6}.
\end{align*}
Summing over $I_0$ and the at most two intervals $J$ yields
\[
 \left|\int_0^m f(u)h(u)\,du\right|
 \leq e^{2m^2}\bigl((9m)^{3/4}+8\bigr)n^{-1/6}.
\]
Choose $n>10m$ large enough that the right-hand side is $<1$. Then $F(\tau^2)/G(\tau^2)>0$ at every positive stationary point $\tau$ of $W$.

\medskip\noindent\textit{Counting the zeros.}
Set $\gamma_0:=0$. By Rolle's theorem, choose $\tau_j\in(\sqrt{\gamma_{j-1}},\sqrt{\gamma_j})$ with $W'(\tau_j)=0$. Since the zeros of $G$ are simple and $G(0)=1$,
\[
 (-1)^{j-1}F(\tau_j^2)>0
 \quad\Longrightarrow\quad
 \exists\,b_j\in(\tau_j^2,\tau_{j+1}^2):\ F(b_j)=0,\quad b_j<\gamma_{j+1}.
\]
By~\eqref{eq:left}, every zero $z$ of $F$ has $\re z>0$, so $|1+t/z|^2=1+(2t\re z+t^2)/|z|^2>1$ for $t>0$. If $F$ had a nonreal pair $a_*,\bar a_*$, then~\eqref{eq:genus} and~\eqref{eq:left} would give, for $t>0$,
\begin{align*}
 1\geq\frac{F(-t)}{G(-t)}
 &\geq\left|1+\frac{t}{a_*}\right|^2\frac{\prod_{j=1}^\infty(1+t/b_j)}{\prod_{j=1}^\infty(1+t/\gamma_j)}\\
 &\geq\left|1+\frac{t}{a_*}\right|^2\frac{\prod_{j=1}^\infty(1+t/\gamma_{j+1})}{\prod_{j=1}^\infty(1+t/\gamma_j)}
 =\frac{|1+t/a_*|^2}{1+t/\gamma_1}\xrightarrow{t\to+\infty}+\infty,
\end{align*}
a contradiction. Thus every zero of $F$ is positive. As $\int e^{ty_1-\Lambda|y|^2}\,\nu_\Lambda(dy)$ is a positive multiple of $F(-R^2t^2)$, we obtain $\LY_{\nu_\Lambda}(\Lambda)$. Lemma~\ref{lem:weights} now gives $\LY_{\nu_\Lambda}(c)$ throughout $[0,\Lambda]$.
\end{proof}

\end{document}